\documentclass[11pt,a4paper]{amsart}
\usepackage[T1]{fontenc}
\usepackage{lmodern}
\usepackage[margin=29mm]{geometry}
\usepackage{amsmath,amssymb,mathtools,microtype,needspace}
\usepackage[hidelinks]{hyperref}
\usepackage[nameinlink,noabbrev,capitalise]{cleveref}
\numberwithin{equation}{section}
\newtheorem{theorem}{Theorem}[section]
\newtheorem{proposition}[theorem]{Proposition}
\newtheorem{lemma}[theorem]{Lemma}
\newtheorem{corollary}[theorem]{Corollary}
\theoremstyle{remark}
\newtheorem{remark}[theorem]{Remark}
\newcommand{\R}{\mathbb R}
\newcommand{\Z}{\mathbb Z}
\newcommand{\N}{\mathbb N}
\newcommand{\T}{\mathbb T}
\newcommand{\HH}{\mathcal H^1}
\newcommand{\eps}{\varepsilon}
\newcommand{\cof}{\operatorname{cof}}
\newcommand{\supp}{\operatorname{supp}}
\newcommand{\loc}{\mathrm{loc}}
\newcommand{\id}{\mathrm{id}}
\newcommand{\E}{\mathcal E}
\newcommand{\dd}{\,dx}

\title[Hardy space functions that are not Jacobians]{Hardy space functions that are not Jacobians}
\author{Durvudkhan Suragan}
\address{School of Computing and Artificial Intelligence, Nazarbayev University\newline Astana, Kazakhstan}
\email{durvudkhan.suragan@nu.edu.kz}
\date{}

\begin{document}

\begin{abstract}
For every $n\ge2$, we construct a compactly supported continuous function of integral zero that is differentiable everywhere and smooth away from the origin, but is not the Jacobian of any $W^{1,n}_{\loc}$ map on a neighborhood of the origin. This gives a negative answer to the Jacobian surjectivity question of Coifman, Lions, Meyer and Semmes and disproves Iwaniec's conjecture on continuous right inverses for the Jacobian. The main estimate shows that bounded, mean-zero trigonometric polynomials on the unit cube can require arbitrarily large $n$-energy, even when no boundary values are prescribed. The proof combines an angular estimate for the cofactor matrix with oscillations at successively separated frequencies. We also prove generic failure of local solvability in the real Hardy space and in $L^p$ for every $1\le p<\infty$.
\end{abstract}

\maketitle

\section{Introduction and main results}

The Jacobian determinant has better integrability than its individual terms suggest. For a map $u=(u^1,\ldots,u^n)$, we write $Du=(\partial_j u^i)_{i,j=1}^n$ for its derivative matrix, with weak derivatives understood for Sobolev maps, and set $Ju=\det Du$. Coifman, Lions, Meyer and Semmes proved that
\begin{equation}\label{eq:clms}
 \|\det Du\|_{\HH(\R^n)}\le C_n\|Du\|_{L^n(\R^n)}^n,
 \quad u\in\dot W^{1,n}(\R^n;\R^n),
\end{equation}
and asked whether every function in the real Hardy space $\HH(\R^n)$ is the Jacobian of a single map in $\dot W^{1,n}(\R^n;\R^n)$ \cite{CLMS}. Their weak factorization theorem represents every $f\in\HH(\R^n)$ as a convergent sum of Jacobians with summable energies. It leaves open whether the sum can always be replaced by one determinant. The distinction is essential: the range of a nonlinear operator need not coincide with the Banach space it generates.

We prove that local solvability can fail even for continuous data. Throughout the paper the equation $\det Du=f$ is understood almost everywhere, and no boundary condition is imposed unless one is explicitly stated.

\begin{theorem}\label{thm:counterexample}
Let $n\ge2$. There is a real function $f\in C_c(\R^n)$ with
\begin{equation}\label{eq:f-properties}
 \int_{\R^n}f\dd=0,\quad
 f\in C^\infty(\R^n\setminus\{0\}),\quad
 f(x)=o(|x|^s)\quad(x\to0)
\end{equation}
for every $s>0$, such that the following holds: for every open neighborhood $U$ of $0$, there is no map $u\in W^{1,n}_{\loc}(U;\R^n)$ satisfying
\begin{equation}\label{eq:jacobian-equation}
 \det Du=f\quad\text{a.e. in } U.
\end{equation}
In particular, $f$ is differentiable everywhere, $Df(0)=0$, and $f\in\HH(\R^n)$.
\end{theorem}

The decay in \eqref{eq:f-properties} concerns the values of $f$. We do not assert continuity of $Df$ at the origin. In fact, $f$ cannot be $C^1$ on any neighborhood of the origin: a $C^1$ right-hand side has a local solution obtained by taking a primitive in one coordinate.

\begin{corollary}\label[corollary]{cor:surjectivity}
For every $n\ge2$, the Jacobian operator
\[
 J:\dot W^{1,n}(\R^n;\R^n)\longrightarrow\HH(\R^n)
\]
is not surjective. For every $1<p<\infty$, the operator
\[
 J:\dot W^{1,np}(\R^n;\R^n)\longrightarrow L^p(\R^n)
\]
is not surjective either. The function $f$ of Theorem \ref{thm:counterexample} lies outside all of these ranges. In particular, none of these operators admits a right inverse.
\end{corollary}

Indeed, a compactly supported bounded function of integral zero is a multiple of a Hardy atom. Also, $f\in L^p$ for every $1\le p\le\infty$, while a map with gradient locally in $L^{np}$ belongs locally to $W^{1,n}$. Thus the obstruction is already present on bounded neighborhoods, before any condition at infinity is considered.

The proof rests on a local energy statement. Put $Q=(0,1)^n$ and $\T^n=\R^n/\Z^n$, and identify periodic functions on $Q$ with functions on $\T^n$. For $q\in L^1(Q)$, define
\begin{equation}\label{eq:energy-definition}
 \E(q)=\inf\left\{\int_Q|Du|^n\dd:
 u\in W^{1,n}(Q;\R^n),\ \det Du=q\text{ a.e. in }Q\right\}.
\end{equation}
Here and below $|A|$ is the Frobenius norm, and the infimum of the empty set is $+\infty$. If $q$ is smooth on $\overline Q$, the admissible class is nonempty: one can take
\begin{equation}\label{eq:primitive}
 u(x)=\left(\int_0^{x_1}q(t,x_2,\ldots,x_n)\,dt,
 x_2,\ldots,x_n\right).
\end{equation}

\begin{theorem}\label{thm:energy}
For every $n\ge2$,
\begin{equation}\label{eq:energy-unbounded}
 \sup\left\{\E(q):q\text{ is a real trigonometric polynomial on }\T^n,
 \ \int_Qq\dd=0,\ \|q\|_\infty\le1\right\}=+\infty.
\end{equation}
\end{theorem}

The energy can therefore diverge while the datum remains smooth and bounded by one. Its derivatives and frequencies are not controlled. We first prove \eqref{eq:energy-unbounded} for smooth periodic data and then use lower semicontinuity and Fej\'er approximation to obtain the stated polynomial version. Rescaled copies of these profiles, with rapidly decreasing amplitudes, give Theorem \ref{thm:counterexample}. No trace, injectivity, or orientation condition is imposed on the maps in \eqref{eq:energy-definition}.

M\"uller's higher integrability theorem for nonnegative Jacobians \cite{Muller,Muller90} preceded \eqref{eq:clms}. Iwaniec conjectured that, for every $n\ge2$ and $1\le p<\infty$, there is a continuous map
\[
 \mathcal R:\mathcal H^p(\R^n)\longrightarrow\dot W^{1,np}(\R^n;\R^n),
 \qquad J\circ\mathcal R=\id,
\]
where $\id$ is the identity map and $\mathcal H^p=L^p$ for $p>1$ \cite{Iwaniec}; see also \cite[Conjecture~1.3]{GKLOpen}. The endpoint formulation also appears in Bonami, Iwaniec, Jones and Zinsmeister \cite[Conjecture~2.1]{BIJZ}. Corollary~\ref{cor:surjectivity} disproves this conjecture for every such $n$ and $p$, since a right inverse would make $J$ surjective.

Lindberg proved non-surjectivity for the \emph{inhomogeneous} space $W^{1,n}(\R^n;\R^n)$ \cite{Lindberg17}; that result does not settle the homogeneous question. A variational and Banach space approach to the planar problem appears in his dissertation \cite{Lindberg15} and is developed further in \cite{Lindberg23}. Hyt\"onen established the corresponding weak factorization result in the $L^p$ range \cite{Hytonen}. Our conclusion concerns a single determinant and is consistent with these factorization theorems.

Guerra, Koch and Lindberg proved a nonlinear open mapping principle that makes surjectivity equivalent to a uniform energy estimate in the whole-space problem \cite{GKLOpen}. They also studied energy minimizers \cite{GKLEnergy} and established generic nonexistence for a Dirichlet problem with positive data and prescribed identity trace \cite{GKLDirichlet}. Their Dirichlet result addresses a question posed by Hogan, Li, McIntosh and Zhang \cite{HLMZ}. The local energy theorem above uses no trace information. It gives a direct route to non-surjectivity and, in \cref{sec:generic}, to a residual set of data that are nowhere locally solvable.

Other nonexistence results concern stronger regularity or geometric restrictions. Burago and Kleiner \cite{BuragoKleiner} and McMullen \cite{McMullen} constructed obstructions to realizing prescribed densities by bi-Lipschitz maps. For the associated pushforward problem, Dymond, Kalu\v{z}a and Kopeck\'a proved that nonexistence within hte large class of Lipschitz regular maps is prevalent among continuous densities \cite{DKK}. Tak\'a\v{c} obtained non-regularity results for convex hulls of Jacobians of uniformly Lipschitz maps, without an injectivity assumption \cite{Takac}. The maps excluded here are arbitrary critical Sobolev maps.

Classical existence results for positive smooth or H\"older data go back to Moser \cite{Moser} and Dacorogna--Moser \cite{DacorognaMoser}. Ye studied the Dirichlet problem for Sobolev data and asked about higher regularity without prescribed boundary values \cite[Section~8, Question~10]{Ye}. Sign-changing data with boundary constraints have also been studied \cite{CupiniDacorognaKneuss}. Rivi\`ere and Ye developed constructions for rough volume densities with H\"older regularity of the transporting maps \cite{RiviereYe}. 

The situation changes sharply below the exponent $n$. Koumatos, Rindler and Wiedemann proved that a prescribed pointwise determinant can be realized in $W^{1,r}$ for $1<r<n$, under the natural integrability assumption and with arbitrary Sobolev boundary values \cite{KRW}. Applied to our bounded datum, their theorem produces a compactly supported $W^{1,r}$ solution for each $1<r<n$, although no critical solution exists near the origin. We record this consequence in Remark \ref{rem:subcritical}.

\subsection*{Our energy argument}

At an invertible matrix $A$, an oscillatory gradient with unit spatial direction $e$ enters the linearized determinant through the cofactor matrix $\cof A$. The relevant quadratic cost is
\[
 z(A,e)=\frac{|A|^{n-2}}{|(\cof A)e|^2}.
\]
Its spherical average is bounded below by a constant times $1/|\det A|$. In dimension two the average is exactly $1/|\det A|$. We exploit this singularity by adding small oscillations to a phase and then taking its sine. A translation symmetry keeps a fixed logarithmic amount of phase mass near zero at every stage.

An energy-bounded sequence need not have gradients pointwise close to its weak limit. If $Du_k\rightharpoonup A=Du$ in $L^n(Q)$, we therefore retain the full energy defect
\[
 \int_Q\bigl(|A|^{n-2}|Du_k-A|^2+|Du_k-A|^n\bigr)\dd.
\]
It controls both the linear response and the nonlinear determinant remainder. Oscillatory testing then forces an energy increase at each new frequency. 

\subsection*{Structure}
Section~\ref{sec:prelim} collects the compactness, matrix, and angular estimates used in the proof. In Section~\ref{sec:phases} we construct bounded oscillatory data and establish the phase-averaging estimates. Section~\ref{sec:increment} proves the energy increase and completes the proof of Theorem~\ref{thm:energy}. We then assemble the continuous counterexample in Section~\ref{sec:construction}. Finally, Section~\ref{sec:generic} proves generic failure of local solvability and records the contrast with subcritical Sobolev spaces.

\subsection*{Notation}

For a scalar function $f$, $Df$ denotes its derivative, identified with its gradient. For real $n\times n$ matrices, $A:B=\sum_{i,j=1}^n A_{ij}B_{ij}$ and $|A|=(A:A)^{1/2}$. We write $I$ for the identity matrix and $(a\otimes b)_{ij}=a_i b_j$ for the tensor product of vectors. For a matrix field $F=(F_{ij})$, divergence is taken row by row:
\[
 (\operatorname{div}F)_i=\sum_{j=1}^n\partial_jF_{ij}.
\]
The cofactor matrix is characterized, for every perturbation matrix $D\in\R^{n\times n}$, by
\[
 \left.\frac{d}{dt}\det(A+tD)\right|_{t=0}=(\cof A):D;
\]
for invertible $A$, $\cof A=(\det A)A^{-T}$, where $A^{-T}=(A^{-1})^T$. Surface measure $d\sigma$ on the unit sphere $S^{n-1}=\{e\in\R^n:|e|=1\}$ is normalized to have total mass one.

We use the usual first-order Sobolev spaces $W^{1,r}$. The subscript $\loc$ denotes membership on every open subset compactly contained in the domain. The homogeneous space $\dot W^{1,r}(\R^n;\R^n)$ consists of $W^{1,r}_{\loc}$ maps with gradient in $L^r$, modulo additive constants.

We use the atomic norm on the real Hardy space: an atom is supported on a cube $R$, has integral zero, and has essential supremum at most $|R|^{-1}$. The norm is the infimum of $\sum_j|\lambda_j|$ over representations $f=\sum_j\lambda_j a_j$ by such atoms. It is equivalent to the usual maximal-function norm \cite{CoifmanWeiss}. In particular, $\HH\subset L^1$, finite sums of bounded atoms are dense in $\HH$, and
\begin{equation}\label{eq:atom-bound}
 \|h\|_{\HH}\le |R|\|h\|_\infty
 \quad\text{if }\supp h\subset R\text{ and }\int h=0.
\end{equation}
All function spaces in the paper are real. Constants denoted by $c_n,C_n>0$ depend only on $n$ and may change from line to line. We set $|A|^0=1$ when $n=2$.

\section{Preliminaries}\label{sec:prelim}

We collect the elementary facts used in the energy argument. The first is the weak continuity of minors, a standard feature of null Lagrangians \cite{BallCurrieOlver}. We include the proof to specify precisely the compactness needed here.

\begin{lemma}\label[lemma]{lem:compactness}
Let $V\subset\R^n$ be a bounded cube and suppose that
\[
 u_k\rightharpoonup u\quad\text{in }W^{1,n}(V;\R^n).
\]
Then $\det Du_k\to\det Du$ in distributions on $V$.
Consequently, the functional $\E$ in \eqref{eq:energy-definition} is lower semicontinuous under $L^1(Q)$ convergence. Whenever $\E(q)<\infty$, the infimum defining $\E(q)$ is attained.
\end{lemma}

\begin{proof}
After passing to a subsequence, Rellich compactness gives $u_k\to u$ strongly in $L^n(V)$. An $r$-minor of a gradient can be written, by expansion along its first row, as a sum of divergences of one component of $u_k$ multiplied by an $(r-1)$-minor. The derivatives falling on the smaller minors cancel by equality of mixed derivatives. The identity holds for Sobolev maps by smooth approximation.

Induct on $r$. First-order minors converge weakly in $L^n$. If $(r-1)$-minors converge weakly in $L^{n/(r-1)}$, the divergence identity and strong convergence of the components identify the distributional limit of every $r$-minor. The required products converge because the dual exponent $n/(n-r+1)$ is at most $n$. For $r<n$, the uniform $L^{n/r}$ bound upgrades distributional convergence to weak convergence in that reflexive space. At $r=n$, distributional convergence is the desired conclusion. Every subsequence has the same possible distributional limit, so the whole sequence converges.

Now let $q_k\to q$ in $L^1(Q)$. There is nothing to prove if $\liminf_k\E(q_k)=+\infty$. Otherwise, pass to a subsequence realizing a finite lower limit and choose maps with determinant $q_k$ and energy at most $\E(q_k)+1/k$. Subtract their means. Poincar\'e's inequality gives a bounded sequence in $W^{1,n}$, and the preceding argument identifies the determinant of a weak limit with $q$. Weak lower semicontinuity of the energy yields
\[
 \E(q)\le\liminf_{k\to\infty}\E(q_k).
\]
The same argument with a fixed datum $q$ gives a minimizer whenever the energy is finite.
\end{proof}

Now we record the matrix estimates needed here. Related scalar remainder identities for the power function appear
in \cite[Theorem~3.1(ii) and its proof]{RS2017}.

\begin{lemma}\label[lemma]{lem:defect}
There are constants $\kappa_n>0$ and $C_n>0$ such that, for all real $n\times n$ matrices $A,D$,
\begin{gather}
 |A+D|^n\ge |A|^n+n|A|^{n-2}A:D
   +\kappa_n\bigl(|A|^{n-2}|D|^2+|D|^n\bigr),\label{eq:convexity}\\
 |\det(A+D)-\det A-(\cof A):D|
   \le C_n\bigl(|A|^{n-2}|D|^2+|D|^n\bigr).\label{eq:det-remainder}
\end{gather}
In particular, if $Du_k\rightharpoonup A=Du$ in $L^n(Q)$, and
\begin{equation}\label{eq:P-definition}
 D_k=Du_k-A,\quad
 P_k=\int_Q\bigl(|A|^{n-2}|D_k|^2+|D_k|^n\bigr)\dd,
\end{equation}
then
\begin{align}
 \int_Q|Du_k|^n\dd
   &\ge\int_Q|A|^n\dd+\kappa_nP_k+o(1),\label{eq:energy-defect}\\
 \|\det Du_k-\det A-(\cof A):D_k\|_{L^1(Q)}
   &\le C_nP_k.\label{eq:integrated-remainder}
\end{align}
\end{lemma}

\begin{proof}
For $n=2$, \eqref{eq:convexity} follows by expanding the square. For $n>2$, Taylor's formula bounds the remainder after the linear term from below by
\[
 n|D|^2\int_0^1(1-t)|A+tD|^{n-2}\,dt.
\]
The integral has a strictly positive minimum on the compact set $|A|+|D|=1$: if it vanished, the affine function $A+tD$ would vanish for every $0<t<1$, which is impossible on that set. Homogeneity now gives \eqref{eq:convexity}, since $(|A|+|D|)^{n-2}$ controls both $|A|^{n-2}$ and $|D|^{n-2}$.

Expand the determinant in powers of $D$. Terms beyond the linear term are bounded by
\[
 C_n\sum_{r=2}^n |A|^{n-r}|D|^r.
\]
If $|D|\le|A|$, each summand is bounded by $|A|^{n-2}|D|^2$; if $|D|>|A|$, each is bounded by $|D|^n$. This proves \eqref{eq:det-remainder}. Finally, integrate and use
\[
 \int_Q |A|^{n-2}A:D_k\dd\longrightarrow0,
\]
which follows from weak convergence and $|A|^{n-2}A\in L^{n/(n-1)}$.
\end{proof}

\begin{lemma}\label[lemma]{lem:averaging}
Let $H$ be a continuous $\Z^n$-periodic function and $w\in L^1(Q)$. Then
\begin{equation}\label{eq:periodic-averaging}
 \lim_{k\to\infty}\int_Q w(x)H(kx)\dd
 =\left(\int_Qw\dd\right)\left(\int_QH(y)\,dy\right),
\end{equation}
where $k$ ranges over positive integers, or over any subsequence tending to infinity.
\end{lemma}

\begin{proof}
Approximate $H$ uniformly by trigonometric polynomials. For a nonzero Fourier mode, \eqref{eq:periodic-averaging} follows from the Riemann--Lebesgue lemma applied to the extension of $w$ by zero. The constant mode gives the right-hand side.
\end{proof}

The next lemma removes the part of a coefficient transverse to an oscillation. 

\begin{lemma}\label[lemma]{lem:projection}
Let $v\in\Z^n\setminus\{0\}$, $e=v/|v|$, and $b(y)=\sin(2\pi v\cdot y)$. Suppose that $w_k\to0$ strongly in $L^n(Q;\R^n)$ and that $Dw_k$ is bounded in $L^n(Q)$. If
\[
 F\in L^{n/(n-1)}(Q;\R^{n\times n}),\quad Fe=0\quad\text{a.e.},
\]
then
\begin{equation}\label{eq:transverse-limit}
 \int_Q b(kx)F(x):Dw_k(x)\dd\longrightarrow0.
\end{equation}
\end{lemma}

\begin{proof}

Approximate $F$ in $L^{n/(n-1)}$ by smooth compactly supported matrix fields, and multiply the approximants on the right by $I-e\otimes e$. The modified approximants annihilate $e$. Since $F=F(I-e\otimes e)$ and right multiplication by an orthogonal projection does not increase the Frobenius norm, the approximation error does not increase. H\"older's inequality makes the approximation error in \eqref{eq:transverse-limit} uniformly small.

For a smooth approximant, integration by parts gives
\[
 \int_Q b(kx)F:Dw_k\dd
 =-\int_Q w_k\cdot b(kx)\operatorname{div}F\dd.
\]
The term in which the derivative falls on $b(kx)$ vanishes, since its gradient is parallel to $e$ and $Fe=0$. The displayed integral tends to zero by strong $L^n$ convergence. No boundary condition on $w_k$ is used.
\end{proof}

Now we derive an angular estimate for the cofactor.
For invertible $A$ and $e\in S^{n-1}$, set
\begin{equation}\label{eq:z-definition}
 z(A,e)=\frac{|A|^{n-2}}{|(\cof A)e|^2}.
\end{equation}

\begin{lemma}\label[lemma]{lem:angular}
For every invertible real $n\times n$ matrix $A$, $n\ge2$,
\begin{equation}\label{eq:angular-bound}
 \int_{S^{n-1}}z(A,e)\,d\sigma(e)
 \ge\frac{1}{\pi|\det A|}.
\end{equation}
For $n=2$ the integral equals $1/|\det A|$.
\end{lemma}

\begin{proof}
Write $C=\cof A$, let $\mu_1\ge\mu_2$ be its two largest singular values, and choose a unit right singular vector $v$ associated with $\mu_1$. On the band
\[
 |e\cdot v|\le t,\quad t=\mu_2/\mu_1,
\]
we have $|Ce|^2\le2\mu_2^2$.

The normalized measure of this band is at least $2t/\pi$. Indeed, by rotation invariance we may take $v$ to be the first coordinate vector. In dimension two the band has measure $2\arcsin(t)/\pi\ge2t/\pi$. For $n\ge3$, the first coordinate of a uniformly distributed point of $S^{n-1}$ has density proportional to $(1-s^2)^{(n-3)/2}$ on $[-1,1]$, which is nonincreasing in $|s|$; hence the band has measure at least $t$, which exceeds $2t/\pi$. Consequently,
\[
 \int_{S^{n-1}}\frac{d\sigma(e)}{|Ce|^2}
 \ge\frac{1}{\pi\mu_1\mu_2}.
\]
If $s_1\ge\cdots\ge s_n$ are the singular values of $A$, then those of $C=(\det A)A^{-T}$ are the numbers $|\det A|/s_i$, so
\[
 \mu_1\mu_2=|\det A|\,s_1\cdots s_{n-2}
 \le |\det A|\,|A|^{n-2}.
\]
When $n=2$, the empty product $s_1\cdots s_{n-2}$ is interpreted as one. This proves \eqref{eq:angular-bound}. In the planar case, direct integration gives
\[
 \frac1{2\pi}\int_0^{2\pi}
 \frac{dt}{\mu_1^2\cos^2t+\mu_2^2\sin^2t}
 =\frac1{\mu_1\mu_2}=\frac1{|\det A|}. \qedhere
\]
\end{proof}

\begin{lemma}\label[lemma]{lem:directions}
Let $\mathcal K$ be a compact set of invertible real $n\times n$ matrices. There are vectors $v_1,\ldots,v_m\in\Z^n\setminus\{0\}$, distinct up to sign, such that, with $e_l=v_l/|v_l|$,
\begin{equation}\label{eq:finite-directions}
 \frac1m\sum_{l=1}^m z(A,e_l)
 \ge\frac{1}{2\pi|\det A|}
 \quad(A\in\mathcal K).
\end{equation}
The list may contain different integer multiples of the same direction.
\end{lemma}

\begin{proof}
The function $(A,e)\mapsto|\det A|z(A,e)$ is uniformly continuous on $\mathcal K\times S^{n-1}$. A sufficiently fine partition of the sphere, followed by approximation of its weights by nonnegative rational numbers of total mass one and of its selected directions by normalized integer vectors, gives a finite weighted average that differs from the spherical average by less than $1/(2\pi)$, uniformly for $A\in\mathcal K$.

Take a common denominator for the rational weights and repeat directions accordingly. Each repetition can be represented by a different positive integer multiple of the corresponding vector. Choose these multiples so that no two Fourier vectors agree up to sign. This does not change $z(A,e_l)$ and gives \eqref{eq:finite-directions} by \cref{lem:angular}.
\end{proof}

\section{Bounded data at separated frequencies}\label{sec:phases}

We now prove Theorem \ref{thm:energy} for smooth periodic data. Suppose, to obtain a contradiction, that
\begin{equation}\label{eq:uniform-bound}
 \E(q)\le B
 \quad\text{whenever }q\in C^\infty(\T^n;\R),\quad
 \|q\|_\infty\le1,\quad\int_Qq\dd=0,
\end{equation}
where $B\ge1$.

Fix $0<\eps<1/4$, to be chosen small in terms of $B$ and $n$. Choose $M\ge2\sqrt n$ so that
\begin{equation}\label{eq:M-choice}
 \frac{B}{\eps M^n}\le1,
\end{equation}
and apply \cref{lem:directions} to
\begin{equation}\label{eq:K-definition}
 \mathcal K=\{A:|A|\le M,\quad\eps/4\le|\det A|\le1\}.
\end{equation}
This compact set is nonempty, since it contains the identity matrix. Fix the resulting vectors $v_l$ and directions $e_l$, and put
\[
 Z=\max_{\mathcal K\times S^{n-1}}z(A,e).
\]
Choose integers $N,K$ satisfying
\begin{equation}\label{eq:NK-choice}
 N\ge\max\{2m^2,mZ^2,1\},\quad
 K\ge2,\quad \Delta=\frac{2\pi}{K}\le\eps.
\end{equation}
All these choices precede the choice of any oscillation frequency.

Set
\begin{equation}\label{eq:h-definition}
\begin{gathered}
 \tau=(Nm)^{-1/2},\quad
 b_l(y)=\sin(2\pi v_l\cdot y),\\
 h(y)=\tau\sum_{l=1}^m b_l(y),\quad
 a=\int_Q\cos h(y)\,dy.
\end{gathered}
\end{equation}

\begin{lemma}\label[lemma]{lem:oscillations}
The quantities in \eqref{eq:h-definition} satisfy
\begin{align}
 &\int_Qh^2\,dy=\frac1{2N},\quad
 1-\frac1{4N}\le a\le1,\quad a^N\ge\frac34,\label{eq:a-bounds}\\
 &\int_Q\sin h\,dy=0,\quad
 \int_Qb_l\cos h\,dy=0,\quad
 \int_Qb_l\sin h\,dy\ge\frac\tau4,\label{eq:b-moments}\\
 &\tau mZ\le1.\label{eq:test-bound-parameter}
\end{align}
\end{lemma}

\begin{proof}
The Fourier vectors are distinct up to sign, so
\[
 \int_Qb_l b_{l'}\,dy=\frac12\mathbf1_{\{l=l'\}}.
\]
This proves the identity for $\int h^2$. The inequality $\cos t\ge1-t^2/2$ gives the bound for $a$, and Bernoulli's inequality gives $a^N\ge3/4$. Since $h$ and $b_l$ are odd under $y\mapsto-y$ on the torus, the first two identities in \eqref{eq:b-moments} follow by symmetry. Also,
\[
 \int_Qb_l h\,dy=\frac\tau2,
\]
while
\[
 \left|\int_Qb_l(\sin h-h)\,dy\right|
 \le\frac{(\tau m)^3}{6}
 =\tau\frac{m^2}{6N}\le\frac\tau{12}.
\]
This proves the remaining estimate in \eqref{eq:b-moments}. Finally, $N\ge mZ^2$ implies \eqref{eq:test-bound-parameter}.
\end{proof}

For a finite list $k_1,\ldots,k_j\in K\N=\{K,2K,3K,\ldots\}$, define
\begin{equation}\label{eq:phase-definition}
 T_j(x)=2\pi x_1+\sum_{i=1}^j h(k_ix),\quad
 q_j(x)=a^{N-j}\sin T_j(x),\quad 0\le j\le N.
\end{equation}
The sum is empty when $j=0$, so $T_0(x)=2\pi x_1$. Let $\theta_j(x)\in[0,2\pi)$ be the representative of $T_j(x)$ modulo $2\pi$. Although $T_j$ itself is not periodic in its first coordinate, $q_j$ and $\theta_j$ are well-defined on the torus.

\begin{lemma}\label[lemma]{lem:phase}
Every $q_j$ is smooth, has mean zero, and satisfies $\|q_j\|_\infty\le1$. Uniformly in the chosen frequency history,
\begin{equation}\label{eq:phase-log}
 \int_{\{\eps\le\theta_j\le1\}}\frac{\dd}{\theta_j}
 \ge\frac1{2\pi}\log\frac1{2\eps}.
\end{equation}
For fixed $k_1,\ldots,k_{j-1}$,
\begin{equation}\label{eq:q-weak-limit}
 q_j\stackrel{*}{\rightharpoonup}q_{j-1}
 \quad\text{in }L^\infty(Q)
 \quad\text{as }k_j\to\infty,\quad k_j\in K\N.
\end{equation}
\end{lemma}

\begin{proof}
Translation of the first coordinate by $1/K$ on the torus preserves every $h(k_i x)$, because $k_i/K$ is an integer. It adds $\Delta$ to the phase modulo $2\pi$. The $K$ translates therefore give equally spaced phases. Their sines sum to zero, proving the mean-zero assertion. The supremum bound follows from \eqref{eq:a-bounds}.

For fixed $x$, let $t_r=\theta_j\bigl(x+(r/K,0,\ldots,0)\bigr)$, $0\le r<K$, be these phases. Since consecutive phases differ by $\Delta\le\eps$, the intervals $[t_r,t_r+\Delta]$ whose left endpoints lie in $[\eps,1]$ cover $[2\eps,1]$. Since $1/t$ is decreasing,
\[
 \Delta\sum_{\eps\le t_r\le1}\frac1{t_r}
 \ge\int_{2\eps}^1\frac{dt}{t}.
\]
Divide by $2\pi$ and integrate in $x$. Translation invariance identifies the average over the $K$ translates with the left-hand side of \eqref{eq:phase-log}.

Finally, expand
\[
 q_j=a^{N-j}\bigl(\sin T_{j-1}\cos h(k_jx)
                   +\cos T_{j-1}\sin h(k_jx)\bigr).
\]
Apply \cref{lem:averaging}. Since $\int_Q\cos h=a$ and $\int_Q\sin h=0$, the weak-star limit is $q_{j-1}$.
\end{proof}

\section{The energy increase}\label{sec:increment}

The following estimate is uniform in all parameters chosen after $\eps$. This uniformity is what allows the increments to accumulate.

\begin{proposition}\label[proposition]{prop:increment}
Under \eqref{eq:uniform-bound}, there is $d_n>0$, depending only on $n$, such that for every $1\le j\le N$ and every fixed $k_1,\ldots,k_{j-1}\in K\N$,
\begin{equation}\label{eq:increment}
 \liminf_{\substack{k_j\to\infty\\k_j\in K\N}}\E(q_j)
 \ge\E(q_{j-1})+\frac{d_n}{N}
 \left(\frac1{2\pi}\log\frac1{2\eps}-1\right).
\end{equation}
\end{proposition}

\begin{proof}
Write $k=k_j$ and choose a sequence realizing the lower limit in \eqref{eq:increment}. By \cref{lem:compactness}, take energy minimizers $u_k$ with $\det Du_k=q_j$, subtract their means, and pass to a subsequence such that
\[
 u_k\rightharpoonup u\text{ in }W^{1,n}(Q;\R^n),
 \quad u_k\to u\text{ in }L^n(Q;\R^n).
\]
Set
\[
 A=Du,\quad C=\cof A,\quad D_k=Du_k-A.
\]
By \cref{lem:compactness,lem:phase},
\begin{equation}\label{eq:limit-constraints}
 \det A=q_{j-1},\quad \int_Q|A|^n\dd\le B.
\end{equation}
Define $P_k$ by \eqref{eq:P-definition}. These quantities are bounded by H\"older's inequality and the energy bound. After a further subsequence, $P_k\to P\ge0$.

Put $\theta=\theta_{j-1}$ and
\begin{equation}\label{eq:good-set}
 G=\{x\in Q:\eps\le\theta(x)\le1,\quad |A(x)|\le M\}.
\end{equation}
On $G$, \eqref{eq:a-bounds} and the inequality $\sin\theta\ge\theta/2$ for $0\le\theta\le1$ give
\begin{equation}\label{eq:good-det}
 \frac\eps4\le a^{N-j+1}\sin\theta=\det A\le\theta,
 \quad \cos\theta\ge\frac12.
\end{equation}
Hence $A(x)\in\mathcal K$ on $G$. Let $z_l(x)=z(A(x),e_l)$ on $G$ and $z_l(x)=0$ off $G$. Define
\begin{equation}\label{eq:test-definition}
 \psi_k(x)=\tau\sum_{l=1}^m z_l(x)b_l(kx),\quad
 H=\tau^2\int_Q\sum_{l=1}^m z_l(x)\dd.
\end{equation}
The coefficients $z_l$ are bounded and measurable, and \eqref{eq:test-bound-parameter} gives $\|\psi_k\|_\infty\le1$. We use $\psi_k$ only in identities between integrable functions; no derivative of these coefficients will be taken.

\subsection*{The prescribed oscillation}

Using $q_{j-1}=a^{N-j+1}\sin T_{j-1}$, we have
\[
 q_j-q_{j-1}=a^{N-j}\bigl[
 \sin T_{j-1}\bigl(\cos h(kx)-a\bigr)
 +\cos T_{j-1}\sin h(kx)\bigr].
\]
By \cref{lem:averaging,lem:oscillations},
\begin{align}
 \lim_{k\to\infty}\int_Q\psi_k(q_j-q_{j-1})\dd
 &=\tau a^{N-j}\sum_{l=1}^m
 \left(\int_Qz_l\cos T_{j-1}\dd\right)
 \left(\int_Qb_l(y)\sin h(y)\,dy\right)\notag\\
 &\ge\frac{3}{32}H.\label{eq:tested-data}
\end{align}
The other terms have zero average because $\int b_l=\int b_l\cos h=0$. On the support of $z_l$, $\cos T_{j-1}=\cos\theta\ge1/2$, while $a^{N-j}\ge3/4$.

By \eqref{eq:integrated-remainder} and $\|\psi_k\|_\infty\le1$,
\begin{equation}\label{eq:tested-remainder}
 \left|\int_Q\psi_k(q_j-q_{j-1})\dd
       -\int_Q\psi_k C:D_k\dd\right|\le C_nP_k.
\end{equation}

\subsection*{The linear response}

For each $l$, the field $z_lC(I-e_l\otimes e_l)$ is bounded, measurable, and annihilates $e_l$. Apply \cref{lem:projection} to $w_k=u_k-u$. It follows that
\begin{equation}\label{eq:projected-linear}
 \int_Q\psi_k C:D_k\dd=\int_QF_k:D_k\dd+o(1),
\end{equation}
where
\begin{equation}\label{eq:F-definition}
 F_k=\tau\sum_{l=1}^m b_l(kx)z_l(Ce_l)\otimes e_l.
\end{equation}
Weighted Cauchy--Schwarz gives
\begin{equation}\label{eq:weighted-cs}
 \left|\int_QF_k:D_k\dd\right|
 \le P_k^{1/2}
 \left(\int_G|A|^{2-n}|F_k|^2\dd\right)^{1/2}.
\end{equation}
All coefficients in the last integral are bounded on $G$: $|A|\le M$ and $|\det A|\ge\eps/4$ there. By periodic averaging and Fourier orthogonality,
\begin{align}
 \lim_{k\to\infty}\int_G|A|^{2-n}|F_k|^2\dd
 &=\frac{\tau^2}{2}\int_G |A|^{2-n}
       \sum_{l=1}^m z_l^2|Ce_l|^2\dd\notag\\
 &=\frac H2.\label{eq:response-norm}
\end{align}
In the second equality we used $|A|^{2-n}z_l^2|Ce_l|^2=z_l$. Distinct Fourier vectors have zero mixed average, even when their normalized directions agree.

Combining \eqref{eq:tested-data}--\eqref{eq:response-norm} yields
\begin{equation}\label{eq:scalar-defect}
 \frac{3}{32}H\le\sqrt{PH/2}+C_nP.
\end{equation}
If $H>0$, divide by $H$ and solve the resulting scalar inequality for $P/H$. If $H=0$, the conclusion is immediate. In either case,
\begin{equation}\label{eq:P-lower}
 P\ge c_nH.
\end{equation}
Thus the estimate still forces an energy defect when the nonlinear remainder accounts for a substantial part of the prescribed determinant.

\subsection*{The logarithmic gain}

By \eqref{eq:finite-directions}, \eqref{eq:good-det}, and $\tau^2m=1/N$,
\begin{align}
 H&\ge\frac1{2\pi N}\int_G\frac{\dd}{|\det A|}
   \ge\frac1{2\pi N}\int_G\frac{\dd}{\theta}\notag\\
 &\ge\frac1{2\pi N}
 \left(\frac1{2\pi}\log\frac1{2\eps}
       -\frac{B}{\eps M^n}\right)\notag\\
 &\ge\frac1{2\pi N}
 \left(\frac1{2\pi}\log\frac1{2\eps}-1\right).\label{eq:H-lower}
\end{align}
For the penultimate inequality, use \cref{lem:phase} and
\[
 \int_{\{\eps\le\theta\le1,\ |A|>M\}}\frac{\dd}{\theta}
 \le\frac1\eps|\{|A|>M\}|
 \le\frac{B}{\eps M^n}.
\]
Finally, since $u$ is admissible in the definition of $\E(q_{j-1})$, \eqref{eq:energy-defect}, \eqref{eq:P-lower}, and \eqref{eq:H-lower} give
\[
 \liminf_k\E(q_j)
 \ge\int_Q|A|^n\dd+\kappa_nP
 \ge\E(q_{j-1})+\frac{d_n}{N}
 \left(\frac1{2\pi}\log\frac1{2\eps}-1\right)
\]
with $d_n>0$ depending only on $n$. This proves \eqref{eq:increment}.
\end{proof}

\begin{proof}[Proof of Theorem \ref{thm:energy}]
Retain the contradiction assumption \eqref{eq:uniform-bound}. The constant $d_n$ in \cref{prop:increment} is independent of $B,\eps,M,m,Z,N,K$ and all frequencies. We may therefore choose $\eps$ at the start of the construction so small that
\[
 L_\eps:=\frac1{2\pi}\log\frac1{2\eps}-1>\frac{2B}{d_n}.
\]
Once the remaining parameters have been fixed, put $\eta=d_nL_\eps/N>0$. For each fixed frequency history, \cref{prop:increment} allows us to choose the next frequency $k_j\in K\N$ large enough that
\[
 \E(q_j)\ge\E(q_{j-1})+\eta/2.
\]
After $N$ such choices,
\[
 \E(q_N)\ge\E(q_0)+N\eta/2
 \ge d_nL_\eps/2>B,
\]
contradicting \eqref{eq:uniform-bound}. Only finitely many successive choices are made. No convergence rate uniform in the earlier frequencies is required.

This proves unboundedness for smooth periodic data. Since \eqref{eq:uniform-bound} was used only for the profiles $q_j$, which are real analytic, the energies of these profiles are already unbounded. To obtain trigonometric polynomials, let $q$ be any such profile and let $q_L$ be its convolution with the tensor Fej\'er kernel of order $L$ on $\T^n$. The kernel is nonnegative and has integral one. Thus $q_L$ is a real trigonometric polynomial with the same mean as $q$, $\|q_L\|_\infty\le\|q\|_\infty$, and $q_L\to q$ uniformly. By \cref{lem:compactness},
\[
 \E(q)\le\liminf_{L\to\infty}\E(q_L).
\]
Given any target value, first choose $q$ with $\E(q)$ above it, and then choose $L$ sufficiently large. This proves \eqref{eq:energy-unbounded}.
\end{proof}

\begin{remark}\label[remark]{rem:parameter-order}
The choices occur in the order
\[
 B,\ \eps,\ M,\ (v_1,\ldots,v_m),\ Z,\ N,\ K,
 \quad\text{then }k_1,\ldots,k_N.
\]
The finite family of directions is fixed before any weak limit of solution gradients is taken, uniformly over the compact matrix set $\mathcal K$. The frequency argument proves existence and gives no effective upper bound for the required frequencies.
\end{remark}

\section{Proof of Theorem \ref{thm:counterexample}}\label{sec:construction}

\begin{proof}
For $r\in\N$, put
\[
 a_r=2^{-r^2},\quad \ell_r=2^{-r-4},\quad
 x_r=2^{-r}(1,0,\ldots,0).
\]
By Theorem \ref{thm:energy}, choose real mean-zero trigonometric polynomials $q^{(r)}$ with $\|q^{(r)}\|_\infty\le1$ and
\begin{equation}\label{eq:profile-energy}
 \E(q^{(r)})>(a_r\ell_r^n)^{-1}.
\end{equation}
The cubes $Q_r=x_r+\ell_rQ$ have pairwise disjoint enlargements
\[
 \widetilde Q_r=x_r+\ell_r(-1,2)^n,
\]
which accumulate only at the origin. Indeed, the first coordinate of $\widetilde Q_r$ lies between $(15/16)2^{-r}$ and $(9/8)2^{-r}$, and $(9/8)2^{-r-1}<(15/16)2^{-r}$.

Choose $\chi\in C_c^\infty((-1,2)^n)$ with $0\le\chi\le1$ and $\chi=1$ on $\overline Q$, and set
\begin{equation}\label{eq:f0-definition}
 f_0(x)=\sum_{r=1}^\infty
 a_r(\chi q^{(r)})\bigl((x-x_r)/\ell_r\bigr).
\end{equation}
At most one term is nonzero at each point. The series defines a compactly supported continuous function, smooth away from zero. On $\widetilde Q_r$,
\[
 |x|\ge\frac{15}{16}2^{-r},\quad |f_0(x)|\le2^{-r^2}.
\]
For every fixed $s>0$,
\[
 \frac{|f_0(x)|}{|x|^s}
 \le\left(\frac{16}{15}\right)^s2^{-r^2+rs}\longrightarrow0
\]
along these supports as $x\to0$; off the supports the quotient is zero. Hence $f_0(x)=o(|x|^s)$ for every $s>0$.

Let $\eta\in C_c^\infty(\{x_1<-1\})$ have integral one, and define
\begin{equation}\label{eq:f-definition}
 f=f_0-\left(\int_{\R^n}f_0\dd\right)\eta.
\end{equation}
This gives \eqref{eq:f-properties}. In particular, $f$ is differentiable at zero with derivative zero, and it is smooth at every other point. Its integral vanishes. Taking a cube $Q_*$ containing its support, \eqref{eq:atom-bound} proves $f\in\HH(\R^n)$.

Suppose that \eqref{eq:jacobian-equation} has a solution in $W^{1,n}_{\loc}(U;\R^n)$ for some open neighborhood $U$ of zero. Choose a smaller neighborhood with compact closure in $U$. For all sufficiently large $r$, $Q_r$ lies in that neighborhood and
\[
 f(x)=a_rq^{(r)}\bigl((x-x_r)/\ell_r\bigr)\quad(x\in Q_r).
\]
The rescaled map
\[
 v_r(y)=\frac{u(x_r+\ell_ry)}{\ell_ra_r^{1/n}},\quad y\in Q,
\]
belongs to $W^{1,n}(Q;\R^n)$ and has determinant $q^{(r)}$. Therefore
\begin{equation}\label{eq:rescaled-energy}
 \int_{Q_r}|Du|^n\dd
 =a_r\ell_r^n\int_Q|Dv_r|^n\,dy
 \ge a_r\ell_r^n\E(q^{(r)})>1.
\end{equation}
Infinitely many disjoint cubes lie in one compact subset of $U$. Summing \eqref{eq:rescaled-energy} contradicts $Du\in L^n_{\loc}(U)$.
\end{proof}

\begin{remark}\label[remark]{rem:regularity}
The profile frequencies may grow arbitrarily fast. The amplitudes in \eqref{eq:f0-definition} control the function values at the origin, without controlling the derivatives on the shrinking cubes. This is why differentiability everywhere is compatible with the obstruction. If $f$ were $C^1$ on a neighborhood of zero, the construction \eqref{eq:primitive}, on a smaller cube and with the lower integration endpoint shifted appropriately, would give a local $C^1$ solution.

For $n=2$, every slice $y\mapsto f(x,y)$ is smooth: for $x\ne0$, the slice meets at most one of the enlarged cubes, while $f(0,y)=0$. Slice-wise smoothness does not give uniform control of $\partial_2 f$ across the slices. This distinction is relevant to the separate-regularity formulation of \cite[Theorem~1.2]{Jana}. For $p>1$, the estimate for the first component in its proof involves
\[
 \sup_{z\in\R}\int_{-R_0}^{R_0}
 |\partial_2 f(t,z)|^{2p}\,dt,
\]
where $R_0>0$ is chosen so that $(-R_0,R_0)^2$ contains the support. The stated slice-wise assumptions alone do not ensure that this quantity is finite. For the function $f$ of Theorem~\ref{thm:counterexample} this quantity is infinite:
otherwise $\sup_z\int_{-R_0}^{R_0}|\partial_2 f(t,z)|\,dt<\infty$, and the primitive \eqref{eq:primitive}, started at $-R_0$, would be a Lipschitz solution near the origin.
\end{remark}

\section{Generic failure on every open set}\label{sec:generic}

The example above is smooth and locally solvable away from the origin. A separate consequence of Theorem \ref{thm:energy} is that failure on every nonempty open set is generic in the natural norm topologies.

\begin{theorem}\label{thm:generic}
Fix $n\ge2$. Let $X$ be either the real Hardy space $\HH(\R^n)$ or the real space $L^p(\R^n)$ for a fixed $1\le p<\infty$. Let $\mathcal N_X$ be the set of all $f\in X$ such that, for every nonempty open set $U\subset\R^n$, there is no $u\in W^{1,n}_{\loc}(U;\R^n)$ with $\det Du=f$ almost everywhere in $U$. Then $\mathcal N_X$ is a dense $G_\delta$ subset of $X$.
\end{theorem}

\begin{proof}
For an open cube $V$ with rational endpoints and an integer $b\ge1$, let
\[
 F_{V,b}=\left\{f\in X:\text{there is }u\in W^{1,n}(V;\R^n),
 \ \det Du=f\text{ in }V,\quad\int_V|Du|^n\dd\le b\right\}.
\]
We show that $F_{V,b}$ is closed and has empty interior.

Suppose $f_k\in F_{V,b}$ and $f_k\to f$ in $X$. In both choices of $X$, convergence holds in $L^1(V)$. Subtract the means of corresponding solutions on $V$ and use Poincar\'e's inequality. A weak $W^{1,n}$ limit has determinant $f$ by \cref{lem:compactness}, and its energy is at most $b$. Thus $f\in F_{V,b}$.

To prove empty interior, approximate an arbitrary datum of $X$ by a bounded $g\in X$. For $\HH$, use a finite sum of bounded atoms; for $L^p$, use a bounded compactly supported function. Choose a cube
\[
 V'=x_0+\ell Q,\qquad \ell>0,
\]
so small that its concentric double $2V'$ lies in $V$. By Theorem \ref{thm:energy}, choose $q$ with mean zero, $\|q\|_\infty\le1$, and
\begin{equation}\label{eq:baire-energy}
 \E(q)>b/\ell^n.
\end{equation}
On $V'$, replace $g$ by $q((x-x_0)/\ell)$.

First take $X=L^p$. Leave the datum unchanged off $V'$, calling the result $\widetilde g$. Then
\[
 \|\widetilde g-g\|_{L^p}
 \le(1+\|g\|_\infty)\ell^{n/p}\longrightarrow0
 \quad(\ell\to0).
\]
Any solution for $\widetilde g$ on $V$ would, by restriction and rescaling on $V'$, have energy at least $\ell^n\E(q)>b$. Hence $\widetilde g\notin F_{V,b}$.

For $X=\HH$, let
\[
 d(x)=q((x-x_0)/\ell)-g(x),\quad x\in V',
\]
and put
\[
 c=-\frac{\int_{V'}d(x)\dd}{|2V'\setminus V'|}.
\]
Define the total perturbation $h$ to equal $d$ on $V'$, $c$ on $2V'\setminus V'$, and zero elsewhere. It has integral zero and
\[
 \|h\|_\infty\le C_n(1+\|g\|_\infty).
\]
By \eqref{eq:atom-bound},
\[
 \|h\|_{\HH}\le C_n\ell^n(1+\|g\|_\infty)\longrightarrow0.
\]
The datum $\widetilde g=g+h$ again agrees with the chosen profile on $V'$ and lies outside $F_{V,b}$ by \eqref{eq:baire-energy}. This proves empty interior in both spaces.

A datum has a $W^{1,n}_{\loc}$ solution on some nonempty open set if and only if it lies in one of the sets $F_{V,b}$. For the forward implication, choose a rational cube compactly contained in the domain of a local solution and then an integer above its energy. The reverse implication follows by taking $U=V$. Thus
\[
 \mathcal N_X=X\setminus\bigcup_{V,b}F_{V,b}.
\]
The union is countable, and every $F_{V,b}$ is closed with empty interior. Baire's theorem completes the proof.
\end{proof}

The local obstruction occurs exactly at the critical Sobolev exponent, in the following sense.

\begin{remark}\label[remark]{rem:subcritical}
The function $f$ in Theorem \ref{thm:counterexample} has the following properties. For every $1<r<n$, there is a compactly supported map
\[
 u_r\in W^{1,r}(\R^n;\R^n)
\]
whose pointwise Jacobian satisfies $\det Du_r=f$ almost everywhere in $\R^n$. For every $r\ge n$, including $r=\infty$, there is no $W^{1,r}_{\loc}$ solution on any neighborhood of the origin.

To see this, choose a bounded cube $\Omega$ with $\supp f\Subset\Omega$. By \cite[Theorem~6.3]{KRW}, for $1<r<n$, a measurable datum $\phi$ with
\[
 \int_\Omega|\phi|^{r/n}\dd<\infty
\]
can be realized as the pointwise determinant of a $W^{1,r}$ map with any prescribed trace in $W^{1-1/r,r}(\partial\Omega;\R^n)$. Apply this with $\phi=f$ and zero trace. The resulting map belongs to the zero-trace space $W^{1,r}_0(\Omega;\R^n)$ and extends by zero to a compactly supported $W^{1,r}$ map on $\R^n$. Its determinant is $f$ almost everywhere, both inside and outside $\Omega$.

For $r\ge n$, local inclusion in $W^{1,n}$ and Theorem \ref{thm:counterexample} give nonexistence.

The map $u_r$ may depend on $r$. Below the critical exponent, a distributional determinant defined through the divergence identity, when well defined, need not agree with the pointwise determinant; see \cite{Muller93,KRW}.
\end{remark}

\subsection*{Funding}
This research is funded by Nazarbayev University under the grant 110326CRP0806
(D.S.).

\subsection*{Data Availability}
This manuscript has no associated data.

\subsection*{Declaration of generative AI}
During the preparation of this work, the author used OpenAI ChatGPT-6 and Claude Opus 5.5 for development of mathematical  arguments, literature searches, proofreading and language editing.

\end{document}